\documentclass[11pt, reqno]{amsart}
\usepackage{a4wide}
\usepackage{hyperref}
\usepackage{amsmath}
\usepackage{paralist}
\usepackage{amssymb}
\usepackage{amsthm}
\usepackage{amscd}
\usepackage{graphicx,mathrsfs}
\usepackage{fontenc}
\usepackage{enumitem}

\begin{document}
\title[degenerate quasilinear elliptic equations]
{Alexandrov-Bakelman-Pucci  estimate for cone degenerate quasilinear elliptic equations}
%{existence theorem and h\"older estimate %Regularity estimation
%for viscosity solutions of cone degenerate elliptic equation}
%\author[ Yawei Wei, Mengnan Zhang]
%{Yawei Wei, Mengnan Zhang}
\author[ Yawei Wei, Mengnan Zhang]
{Yawei Wei, Mengnan Zhang}

\address{Yawei Wei \newline
School of Mathematical Sciences and LPMC\\ Nankai University\\ Tianjin 300071, China}
\email{weiyawei@nankai.edu.cn}

\address{Mengnan Zhang \newline
School of Mathematical Sciences \\ Nankai University\\ Tianjin 300071, China}
\email{1120220030@mail.nankai.edu.cn}

%\address{Yawei Wei \newline
%School of Mathematical Sciences and LPMC\\ Nankai University\\ Tianjin 300071, China}
%\email{weiyawei@nankai.edu.cn}

%\address{Mengnan Zhang \newline
%School of Mathematical Sciences \\ Nankai University\\ Tianjin 300071, China}
%\email{1120220030@mail.nankai.edu.cn}

% ÐÞ¸Ä


%\begin{abstract} This paper concerns the cone degenerate quasilinear elliptic equations. Based on the significant work of L. A. Caffarelli,  M. G. Crandall et al. in \cite{LMMA},  and  P. Felmer et al.  in \cite{GPF}, we obtain the  Alexandrov-Bakelman-Pucci  estimate of the viscosity solutions  by  establishing  a framework of cone degenerate operators.
%\end{abstract}

\begin{abstract}
This paper concerns the cone degenerate quasilinear elliptic equations driven by the cone degenerate $p$-Laplacian arising from cone calculus. Based on the significant work of L. A. Caffarelli, M. G. Crandall, P. Felmer, and others
on classical fully nonlinear elliptic equations, we establish the  Alexandrov-Bakelman-Pucci (ABP)  estimate for   viscosity solutions  by  developing  a framework for cone degenerate operators.
The main difficulty arises from the cone degeneracy, which prevents the direct application of techniques developed for  classical fully nonlinear elliptic equations. By introducing the cone distance and setting up a framework for  cone degenerate operators, we overcome the difficulties caused by the cone degeneracy. This framework provides an approach for studying cone degenerate operators and their associated viscosity solutions. Based on this framework, we  derive the ABP estimate for viscosity solutions. The result extends the classical ABP estimate to  cone degenerate quasilinear elliptic equations and provides a useful tool for further analysis of viscosity solutions of cone degenerate equations.
 \end{abstract}

\maketitle
\numberwithin{equation}{section}
\newtheorem{Theorem}{Theorem}[section]
\newtheorem{Remark}{Remark}[section]
\newtheorem{lemma}{Lemma}[section]
 \newtheorem{corollary}{Corollary}[section]
\newtheorem{assumption}{Assumption}[section]
\newtheorem{definition}{Definition}[section]
\newtheorem{Proposition}{Proposition}[section]
\newcommand{\R}{\mathbb{R}}
\newcommand{\B}{\mathbf{B}}
\newcommand{\e}{{\mathcal {E}}}
\newcommand{\M}{{\mathcal{H}}}
\newcommand{\Y}{{\mathbf{P}}}
\allowdisplaybreaks

\section{Introduction}
In this paper, we study the  cone degenerate quasilinear elliptic equations:
\begin{equation}\label{eq:11}
t^{-p}div_ \mathbb{B}(|\nabla_ \mathbb{B}u|^{p-2}\nabla_ \mathbb{B}u)
     +t^{-p}(n-p)|\nabla_ \mathbb{B}u|^{p-2}(t\partial_t u)=f(t,x) \ \ \ \ \text{for}\ (t,x) \in \mathbb{B}.
     \end{equation} Here $p>2,n\geq 3$,  and the function $f(t,x)$ is continuous in $\mathbb{B}$. The domain $\mathbb{B}= (0,1)\times X $ is the stretched  conical domain,
  and X is a bounded  connected open set in $\mathbb{R}^{n-1}$ with smooth boundary. For $t>0$ and $x\in $ X, we denote\begin{equation}\label{eq:12}
\nabla_\mathbb{B}:=(t \partial_t,\partial_{ x_1},...,\partial _{x_{n-1}})
 \ \text{and} \ \text{div}_\mathbb{B}:=\nabla_\mathbb{B}\cdot.\end{equation}

 The nonlinear  equation \eqref{eq:11} comes from the calculus on manifolds with conical singularities, see \cite{ESJS,ES,BWS}.   A finite dimensional manifold $\mathscr{B}$ with conical singularities is a topological space with a finite subset $$\begin{aligned}\mathscr{B}_0= \left\{b_1, \dots, b_M\right\} \subset \mathscr{B}
 \end{aligned}$$
 of conical singularities, with the  following  two properties:

1. $\mathscr{B} \backslash\mathscr{B}_0$ is a $C^{\infty}$ manifold;

2. Every $b \in \mathscr{B}_0$ has an open neighbourhood $U$ in $\mathscr{B}$, such that there is a homeomorphism
$$
\varphi: U \rightarrow X^{\Delta},
$$
and $\varphi$ restricts to a diffeomorphism
$$
\varphi^{\prime}: U \backslash\{b\} \rightarrow X^{\wedge} .
$$
Here $X$ is  a bounded connected open subset in $\mathbb{R}^{n-1}$ with smooth boundary, and we set
$$
X^{\Delta}=\overline{\mathbb{R}}_{+} \times X /(\{0\} \times X) .
$$
This local model is interpreted as a cone with the base $X$. Since the analysis is formulated off the singularity, it makes sense to pass to
$$
X^{\wedge}=\mathbb{R}_{+} \times X,
$$
so called the open stretched cone with the base $X$. In \eqref{eq:11} we take the simplest case of finite stretched cone such as
$$
\mathbb{B}=(0,1) \times X \text { and }  \partial\mathbb{B}=(\{1\}\times X)\cup ((0,1]\times (\partial X)).
$$
%as a local model of stretched cone-manifold (i.e. manifold with conical singularities) with dimension $N \geq 3$. Here $X$ is bounded open set in $\mathbb{R}^{N-1}$ with smooth boundary, and $x
%=\left(x_1, \ldots, x_{N-1}\right) \in X$. Let $\partial \mathbb{B}=\{1\}\times X\cup(0,1]\times \partial X$ be the boundary of $ \mathbb{B}$.

%The typical linear differential operators on a manifold with conical singularities, are called Fuchs type, if the operators in a neighborhood of $t
%=0$ are of the following form
%$$
%A=t^{-m} \sum_{k=0}^m a_k\left(t\right)\left(-t \frac{\partial}{\partial t}\right)^k
%$$
%with the coefficients $a_k\left(t\right) \in C^{\infty}\left(\overline{\mathbb{R}}_{+}, \operatorname{Diff}^{m-k}(X)\right)$.
The Riemannian metric on $X^{\wedge}=\mathbb{R}_{+} \times X$ is endowed with
$$
g:=d t^2+t^2 d x^2.
$$
Then we have
$$
g=\left(g_{i j}\right)=\left(\begin{array}{cccc}
1 & & & \\
& t^2 & & \\
& & \ldots & \\
& & & t^2
\end{array}\right)\quad  \text{and}  \quad\left(g^{i j}\right)= \left(g_{i j}\right)^{-1} =\left(\begin{array}{cccc}
1 & & & \\
& t^{-2} & & \\
& & \ldots & \\
& & &  t^{-2}
\end{array}\right)
$$
with $G=\sqrt{\left|\operatorname{det}\left(g_{i j}\right)\right|}=t^{n-1}$, where the rest part is $0$.  Then the gradient with contra-variant components is as the follows,
$$
\nabla_g u=\left(g^{j 1}\frac{\partial u}{\partial t}+\sum_{k=2}^{n} g^{j k} \frac{\partial u}{\partial x_{k-1}}\right)_{j=1, \ldots, n}=\left(\frac{\partial}{\partial t},t^{-2} \frac{\partial}{\partial x_1}, \ldots, t^{-2} \frac{\partial}{\partial x_{n-1}}\right)u.
$$
Moreover, we have
$$
\left|\nabla_g u\right|^2=\left(\nabla_g u, \nabla_g u\right)_g=t^{-2}\left(\left(t \partial_{t} u\right)^2+\left(\partial_{x_1} u\right)^2+\ldots+\left(\partial_{x_{n-1}} u\right)^2\right) .
$$
 For convenience of notation, we set $(y_1, y_2, y_3 \cdots, y_n)= (t,x_1, x_2, \cdots, x_{n-1}) .$
Now we calculate the $p$-Laplace operator near to the conical singularity as follows:
$$\begin{aligned}
\Delta_{p g}u= \operatorname{div}_g\left(\left|\nabla_g u\right|^{p-2} \nabla_g u\right)
=  G^{-1} \left( \sum_{j=1}^{n} \frac{\partial}{\partial y_{j}}\right)\left(G\left|\nabla_g u\right|^{p-2}\left( \sum_{k=1}^{n} g^{j k} \frac{\partial u}{\partial y_{k}}\right)\right).\end{aligned}
$$
Then we have
$$
\begin{aligned}
\Delta_{p g} u
= &\operatorname{div}_g\left(\left|\nabla_g u\right|^{p-2} \nabla_g u\right) \\
=: & t^{-p} \operatorname{div}_{\mathbb{B}}\left(\left|\nabla_{\mathbb{B}} u\right|^{p-2} \nabla_{\mathbb{B}} u\right)+t^{-p}(n-p)\left|\nabla_{\mathbb{B}} u\right|^{p-2}\left(t{\partial_{t}}u\right).
\end{aligned}
$$

 Viscosity solutions were introduced by M. G. Crandall and P. L. Lions in \cite{MP} for the case of Hamilton-Jacobi equations and extended to the case of second-order elliptic equations by the authors  in \cite{LMMA} and  \cite{HP2}.

The Alexandrov-Bakelman-Pucci (ABP) estimate is an  important part of regularity theory, widely used to establish the Harnack inequality and H\"older estimate. In \cite{LX}, L. A. Caffarelli and X. Cabr\'e obtained the ABP estimate for second-order elliptic equations by utilizing the convex envelope of functions.  The  ABP estimate was  also established    in \cite{LMMA} for  viscosity solutions of fully nonlinear
equations with measurable ingredients. Furthermore, this result was generalized to fully nonlinear elliptic equations modeled after the $q$-Laplacian in \cite{GPF,CI}. It is worth noting that the above works were all restricted to bounded domains. In recent years, the  authors of \cite{MLA, IIV, IFA} have extended the ABP estimate to certain unbounded domains via the weak Harnack inequality. Finally, we refer the reader to \cite{PG,SKAS,AV} and the references therein for other recent developments on this topic.

Beyond its fundamental role in the regularity theory of elliptic equations, the ABP estimate is closely connected with optimal transport through global supporting contacts, convex duality, and gradient maps.  In \cite{XCA}, X. Cabr\'e gave an elegant proof of the isoperimetric inequality based on what has become known as the ABP technique.
  As explained by S. Brendle in \cite{SB},  X. Cabr\'e's  ABP method is, in a certain sense, dual to the optimal transport approaches developed independently by R. J. McCann  in \cite{RJM,RJM1} and N. S. Trudinger in  \cite{NST}. The transport approach prescribes the determinant of the Hessian of a convex potential and derives a lower bound for its trace, whereas the ABP method uses an auxiliary linear elliptic equation to control the trace and then estimates the determinant where the Hessian is positive semidefinite.       By using optimal transport theory, B. Han in \cite{HBX} established a sharp  ABP type estimate on metric measure spaces with synthetic Riemannian Ricci curvature lower bounds, and proved some
geometric and functional inequalities including a functional ABP estimate. In \cite{HBXZX}, following the inverse viewpoint of \cite{HBX}: the function defining the contact set is prescribed, and the corresponding marginals can be recovered from it, B. Han and Z. Xu established an inverse optimal-transport principle for the ABP contact set of an immersed submanifold.  For any target density, an optimal plan supported on the corresponding set of contact pairs can be constructed. Furthermore, they obtained the sharp ellipsoidal Michael-Simon-Sobolev inequality for codimensions at most four.

Our main work is to obtain  the ABP estimate for the viscosity solutions to  cone degenerate quasilinear elliptic equations \eqref{eq:11}. In view of the connection between ABP contact sets and inverse optimal transport in \cite{HBX,HBXZX}, the methods developed in this
paper may provide useful tools for studying transport problems
associated with cone degenerate equations. Exploring such
applications is a natural direction for future research.

Now, we will introduce some notations  for this paper.
\begin{itemize}[leftmargin=*]\label{notation}
\item[]  $\bullet\ \mathbb{R}_{+}^{n}$ :  $\mathbb{R}_{+}\times\mathbb{R}^{n-1}$.
\item[]  $\bullet\ u^{+}(\textup{resp}. \  u^{-})$ :  $\max\{u,0\}(\textup{resp}. \  \max\{-u,0\})$.
\item[] $\bullet \ USC(\textup{resp}. \  LSC)$:  upper (resp. lower) semicontinuous.
\item[]$\bullet\ B((t,x),r)$: the Euclidean ball with $(t,x)$ as the center and $r$ as the radius.
\item[]$\bullet\ B_{\mathbb{B}}((t,x),r)$: the cone ``ball'' with $(t,x)$ as the center and $r$ as the radius defined in \eqref{eq:73}.
    \item[]$\bullet\ S^n$: the space of $n\times n$ real symmetric matrices.
   \item[] $\bullet\ \mathrm{diag}(v_1, v_2, \dots, v_n)$: the $n \times n$ diagonal matrix with  $v_1, v_2, \dots, v_n$ on its main diagonal and zeros elsewhere.
 \end{itemize}

\begin{definition}[\cite{HXY}, Definition 2.2]For $(t,x)\in \mathbb{R}_{+}^{n},$ it is said that $u(t,x)\in L_{q}(\mathbb{R}_{+}^{n},\frac{dt}{t}dx)$ if
$$ || u||_{L_{q}(\mathbb{R}_{+}^{n})}=\left(\int_{\mathbb{R}_{+}} \int_{\mathbb{R}^{n-1}}t^n|u(t,x)|^{q}\frac{dt}{t}dx\right)^{\frac{1}{q}}<\infty.$$
Moreover, the weighted $L_q$-space with weight data $\gamma\in\mathbb{R}$ is denoted by $L_q^{\gamma}(\mathbb{R}_{+}^{n},\frac{dt}{t}dx),$ namely, if $u(t,x)\in L_q^{\gamma}(\mathbb{R}_{+}^{n},\frac{dt}{t}dx)$, then $t^{-\gamma}u(t,x)\in L_{q}(\mathbb{R}_{+}^{n},\frac{dt}{t}dx),$ and
$$|| u||_{L^{\gamma}_{q}(\mathbb{R}_{+}^{n})}=\left(\int_{\mathbb{R}_{+}} \int_{\mathbb{R}^{n-1}}t^n|t^{-\gamma}u(t,x)|^{q}\frac{dt}{t}dx\right)^{\frac{1}{q}}<\infty. $$
\end{definition}
Now, we state our main result in the following.
 \begin{Theorem}\label{T1}
    Let $u\in C(\overline{\mathbb{B}}\cup (\{0\}\times \overline{X}))$ be a  viscosity subsolution of \eqref{eq:11} on $\{(t,x)\in\mathbb{B}\big| \ u(t,x)>0\}$. If $f \in C( {\mathbb B})\cap {L_{n}^{\frac{1}{n}-1}(\mathbb{B})}$,  %and $\mathop{\sup v}\limits_{\mathbb{{B}}}< \infty$,
     then
      \begin{equation}\label{eq:16}
         \mathop{\sup }\limits_{\mathbb{B}}u  \leq \mathop{\sup }\limits_{\partial\mathbb{B}\cup(\{0\}\times \overline {X})}u^{+}+C \displaystyle  \operatorname{diam}(\mathbb{B}) ||f^-||^{\frac{1}{p-1}}_{L_{n}^{\frac{1}{n}-1}(\Gamma^{+}(u,\mathbb{B}))}.
      \end{equation}
      Here $ \Gamma^{+}$ is defined in  Definition \ref{Define2.1}, $\displaystyle \operatorname{diam}(\mathbb{B})=\sup_{\left((t,x),(s,y)\right)\in \mathbb{B}\times\mathbb{B}}|(t,x)-(s,y)|$, and \begin{equation}\label{eq:43}C = \left(\exp\left(\frac{(p-1)2^{n-2}}{ \omega_nn^{n-1}}\left(1+\int_{\Gamma^{+}(u,\mathbb{B})} (|n-p+1|+p-2)^n{t}^{n-1} \frac{dt}{t}dx\right)\right)-1\right)^{\frac{1}{n(p-1)}}.\end{equation}
      Similarly, let $u\in C(\overline{\mathbb{B}}\cup (\{0\}\times \overline{X}))$  be a  viscosity supersolution of \eqref{eq:11} on $\{(t,x)\in\mathbb{B}\big| \ u(t,x)<0\}$. If $f \in C( {\mathbb B})\cap {L_{n}^{\frac{1}{n}-1}(\mathbb{B})}$,  then
      \begin{equation}\label{eq:17}
          \mathop{\sup }\limits_{\mathbb{B}}u^{-}\leq\mathop{\sup }\limits_{\partial\mathbb{B}\cup(\{0\}\times \overline {X})}u^{-}+\tilde{C} \displaystyle \operatorname{diam}(\mathbb{B}) ||f^+||^{\frac{1}{p-1}}_{L_{n}^{\frac{1}{n}-1}(\Gamma^{+}(-u,\mathbb{B}))},
      \end{equation}
        where the constant $\tilde{C}$ is obtained from \eqref{eq:43} by replacing \(u\) with \(-u\).
      %ÕâÀïCÐèÒª½øÒ»²½È·¶¨¡£
 \end{Theorem}

In particular, the ABP estimate still holds for the cone degenerate Laplace equations, which corresponds to the case $p=2$ of \eqref{eq:11}, as follows:
\begin{equation}\label{eq:32}
t^{-2}div_ \mathbb{B}(\nabla_ \mathbb{B}u)
     +t^{-2}(n-2)(t\partial_t u)=f(t,x) \ \ \ \ \text{for}\ (t,x) \in \mathbb{B}.
     \end{equation}
      Its proof is analogous to that of Theorem \ref{T1}.
\begin{corollary}
    Let $u\in C(\overline{\mathbb{B}}\cup (\{0\}\times \overline{X}))$ be a  viscosity subsolution of \eqref{eq:32} on $\{(t,x)\in\mathbb{B}\big| \ u(t,x)>0\}$. If $f \in C( {\mathbb B})\cap {L_{n}^{\frac{1}{n}-1}(\mathbb{B})}$,  %and $\mathop{\sup v}\limits_{\mathbb{{B}}}< \infty$,
     then
      \begin{equation}
         \mathop{\sup }\limits_{\mathbb{B}}u  \leq \mathop{\sup }\limits_{\partial\mathbb{B}\cup(\{0\}\times \overline {X})}u^{+}+C \displaystyle  \operatorname{diam}(\mathbb{B}) ||f^-||_{L_{n}^{\frac{1}{n}-1}(\Gamma^{+}(u,\mathbb{B}))}.
      \end{equation}
      Similarly, let $u\in C(\overline{\mathbb{B}}\cup (\{0\}\times \overline{X}))$  be a  viscosity supersolution of \eqref{eq:32} on $\{(t,x)\in\mathbb{B}\big| \ u(t,x)<0\}$. If $f \in C( {\mathbb B})\cap {L_{n}^{\frac{1}{n}-1}(\mathbb{B})}$,  then
      \begin{equation}
          \mathop{\sup }\limits_{\mathbb{B}}u^{-}\leq\mathop{\sup }\limits_{\partial\mathbb{B}\cup(\{0\}\times \overline {X})}u^{-}+\tilde{C} \displaystyle \operatorname{diam}(\mathbb{B}) ||f^+||_{L_{n}^{\frac{1}{n}-1}(\Gamma^{+}(-u,\mathbb{B}))}.
      \end{equation}
        Here $\displaystyle \operatorname{diam}(\mathbb{B})=\sup_{\left((t,x),(s,y)\right)\in \mathbb{B}\times\mathbb{B}}|(t,x)-(s,y)|$, $ \Gamma^{+}$ is defined in  Definition \ref{Define2.1}, while  the constants $C$ and $\tilde{C}$ are  given by Theorem \ref{T1} with $p=2$.

 \end{corollary}

This paper concerns a class of non-divergence  nonlinear elliptic equations driven by the cone degenerate $p$-Laplacian, which  is motivated by cone calculus, \cite{ES,BWS}. Here we highlight the contributions of this paper as follows.  Firstly, the cone degenerate $p$-Laplacian reflects the geometric characteristics of the conical singularity on the straight cone, and has been rarely studied.  Analogous to the classical situation, in this paper,  we establish   the ABP   estimate for the viscosity solutions to \eqref{eq:11}. Secondly, the cone degeneracy causes challenges in the calculus.  To address this, we introduce a cone distance in Definition \ref{U:cone 9}, within which we establish the framework of cone degenerate operators and perform a more refined calculus.

 This paper is organized as follows. In Section 2, we  present the relevant definitions, remarks, and  lemmas.  In Section 3, we  prove Theorem \ref{T1}  to obtain the ABP estimate for  viscosity solutions to cone degenerate quasilinear elliptic equations \eqref{eq:11}.
\section{ Preliminaries}
In this section, we introduce the relevant  definitions, remarks, and   lemmas.
 First, we introduce the distance on the cone.
\begin{definition}[\cite{CLT}, Distance on cone]\label{U:cone 9}
Since the metric on cone is $ds^2=\frac{1}{t^2}(
dt)^2+\sum_{i=1}^{n-1}(dx_i)^2$, the distance between points $(t,x)=(t,x_1,\cdot\cdot\cdot,x_{n-1})$ and $(t_0,x_0)=(t_0,x_1^0,\cdot\cdot\cdot,x_{n-1}^0)$ on cone is obtained as
 \begin{equation}
  d_{\mathbb{B}}((t,x),(t_0,x_0))=\sqrt{(\ln t-\ln t_0)^2+\sum_{i=1}^{n-1}(x_i-x_i^0)^2}.
  \end{equation}
 Define $|(t,x)-(t_0,x_0)|_{\mathbb{B}}=: d_{\mathbb{B}}((t,x),(t_0,x_0))$. Furthermore,  the open ``ball'' in $ \mathbb{R}_{+}^{n} $ in the sense of measure $\frac{dt}{t}dx$ with center $w=(s,y)=(s,y_1,\cdots,y_{n-1})\in \mathbb{R}_{+}^{n}$ and radius $r$ is introduced as follows:
\begin{equation}\label{eq:73}
B_{\mathbb{B}}((s,y),r):= \left\{ (t,x) \in \mathbb{R}_+^n\ \big{|}\ (\ln t-\ln s)^2+\sum_{i=1}^{n-1}(x_i-y_i)^2<r^2\right\}.
 \end{equation}

\end{definition}

Next, we  provide the definition of the viscosity  solutions.
\begin{definition}[\cite{CHLWZ}, Viscosity solution]\label{D1}
 Suppose $G$ is a real-valued continuous function on $\Gamma=\mathbb B\times \mathbb{R} \times \mathbb{R}^n \times S^n$
and  {for any} $A\ge B$,
 $$G((t,x),w,P,A)  \ge G((t,x),w,P,B).$$
 A function $u\in LSC(\mathbb{B})(\text{resp}.u\in USC(\mathbb{B}))$ is called a viscosity supersolution $(\text{resp.subsolution})$
of the following equation
\begin{equation} \label{H1}
    G((t,x),u,\nabla_\mathbb{B}u,\nabla_\mathbb{B}^2u)=0,
\end{equation}
   %that is $A-B$ is positive semidefinite matrix.
 if for all ${\phi}\in C^2(\mathbb{B})$  the following inequality holds at each local minimum $($resp.
maximum$)$ point $(t_0,x_0)\in \mathbb{B}$ of $u-{\phi}$% at $(t_0,x_0)\in \mathbb{B}$ attach a local minimum
$$G((t_0,x_0),u(t_0,x_0),\nabla_\mathbb{B}{\phi}(t_0,x_0),\nabla_\mathbb{B}^2{\phi}(t_0,x_0)) \le (resp. \geq) 0.$$
The function $u$ is called a viscosity solution of \eqref{H1} if it is both a subsolution and a supersolution.
\end{definition}

\begin{definition}[\cite{LX}, Pucci operators]\label{D11}
For $0<\lambda\leq  \Lambda$  and $M\in S^n$,  the Pucci operators are defined as follows:
    \begin{equation}
         \mathcal{M}^+_{\lambda,\Lambda}(M)=\sup \limits_{\lambda I\le A\le \Lambda I} tr(AM)=\Lambda \sum \limits_{e_i>0} e_i+\lambda \sum\limits_{e_i<0} e_i,
         \end{equation}
         \begin{equation}
        \mathcal{M}^-_{\lambda,\Lambda}(M)=\inf \limits_{\lambda I\le A\le \Lambda I} tr(AM)=\lambda \sum \limits_{e_i>0} e_i+\Lambda \sum\limits_{e_i<0} e_i,
        \end{equation}
where $\{e_i\}$ are eigenvalues of $M$.
\end{definition}
Next, for convenience, we will simplify $\eqref{eq:11}$ in the non-trivial case $|\nabla_\mathbb{B}u|\neq 0$.
%\begin{equation} \label{H2}
%        t^{-p}div_B(|\nabla_Bu|^{p-2}\nabla_Bu)
%        +t^{-p}(n-p)|\nabla_Bu|^{p-2}(t\frac{\partial u}{\partial t})=f(t,x)   \ \ \ \  \forall(t,x) \in \mathbb{B}
%\end{equation}
%$\mathbb{B}=(0,1)\times X,$  here $ X$ be a bounded compact subset in $R^{n-1}$.\\
  %  First, we use two-dimensional as an example to simplify the equation.(ÕâÀﻹÐèÒªÖØмÆËãһϡ£)
    \begin{equation}\label{eq:56}\begin{aligned}
   & div_\mathbb{B}(|\nabla_\mathbb{B}u|^{p-2}\nabla_\mathbb{B}u)
= t\partial_t(|\nabla_\mathbb{B}u|^{p-2}(t\partial_tu))+\sum_{i=1}^{n-1} \partial_{x_i}\Big(|\nabla_{\mathbb{B}} u|^{p-2}\, \partial_{x_i} u\Big) \\
     = &|\nabla_\mathbb{B}u|^{p-2} (t\partial_t)^2u  + |\nabla_\mathbb{B}u|^{p-2} \partial_{x_{1}}^2u+\cdots +|\nabla_\mathbb{B}u|^{p-2} \partial_{x_{n-1}}^2u\\&+(p-2)t\partial_tu|\nabla_\mathbb{B}u|^{p-3}\frac{\nabla_\mathbb{B}u}{|\nabla_\mathbb{B}u|}\cdot \left((t\partial_t)^2u,(t\partial_t)\partial_{x_1}u,\cdots,(t\partial_t)\partial_{x_{n-1}}u \right)\\
      &+(p-2)\partial_{x_{1}}u|\nabla_\mathbb{B}u|^{p-3}\frac{\nabla_\mathbb{B}u}{|\nabla_\mathbb{B}u|}\cdot \left(\partial_{x_1}(t\partial_t)u,\partial_{x_1}^2u, \cdots,  \partial_{x_1} \partial_{x_{n-1}}u \right) +\cdots\\
      &+(p-2)\partial_{x_{n-1}}u|\nabla_\mathbb{B}u|^{p-3}\frac{\nabla_\mathbb{B}u}{|\nabla_\mathbb{B}u|}\cdot \left(\partial_{x_{n-1}}(t\partial_t)u,\partial_{x_{n-1}}\partial_{x_1}u, \cdots, \partial_{x_{n-1}}^2 u \right) \\
     =&|\nabla_\mathbb{B}u|^{p-2}tr\Bigg(\bigg(I+(p-2)\frac{\nabla_\mathbb{B}u^T}{|\nabla_\mathbb{B}u|}\frac{\nabla_\mathbb{B}u}{|\nabla_\mathbb{B}u|}\bigg)\nabla_\mathbb{B}^2u\Bigg).
     \end{aligned}\end{equation}

We denote $$Q(u)=I+(p-2)\frac{\nabla_\mathbb{B}u^T}{|\nabla_\mathbb{B}u|}\frac{\nabla_\mathbb{B}u}{|\nabla_\mathbb{B}u|},$$ and then \eqref{eq:11}  can be rewritten  as
\begin{equation}\label{H3}
    t^{-p}|\nabla_\mathbb{B}u|^{p-2}tr(Q(u)\nabla_\mathbb{B}^2u)+t^{-p}(n-p)|\nabla_\mathbb{B}u|^{p-2}(t\partial_t u)=f(t,x).
\end{equation}
\begin{Remark}\label{R1}
    Since $\displaystyle \frac{\nabla_\mathbb{B}u}{|\nabla_\mathbb{B}u|}$ is a unit vector, the  eigenvalues of $\displaystyle \frac{\nabla_\mathbb{B}u^T}{|\nabla_\mathbb{B}u|}$$\displaystyle \frac{\nabla_\mathbb{B}u}{|\nabla_\mathbb{B}u|}$ are $1,0,\cdots$, $0$. So the eigenvalues of matrix $Q(u)$ are $p-1,1,\cdots,1$.  Furthermore, since  $ p> 2$,  %$\forall \ p $,
    we can take $\lambda=1,\ \Lambda=p-1$ such that
    $\lambda I \leq Q(u) \leq \Lambda I.$
   %$\Lambda\ge \lambda\ge 0,$
 %  So $\Lambda I \Le Q\Le \Lambda I$.
 According to  Definition $\ref{D11}$, we can derive that
 $$\mathcal{M}^-_{1,p-1}(\nabla_\mathbb{B}^2u) \le tr(Q\nabla_\mathbb{B}^2u) \le \mathcal{M}^+_{1,p-1}(\nabla_\mathbb{B}^2u).$$
 \end{Remark}

Next, we introduce the definition and fundamental properties of the sup/inf-convolution with respect to the Euclidean metric.

\begin{definition}[\cite{LMMA}]Let $\Omega$  be a domain of  $\mathbb{R}^n$ and let $u$ be a  bounded function defined on $\Omega$.
 The inf-convolution of  u is defined as
 \begin{equation}\label{eq:4}u_{\epsilon,E}(x):=\mathop{\inf }\limits_{y\in \Omega}\left(u(y)+\frac{|x-y|^2}{2\epsilon}\right),\end{equation}
and the sup-convolution of  u is defined  as
\begin{equation}\label{eq:14} u^{\epsilon}_{E}(x):=\mathop{\sup }\limits_{y\in \Omega}\left(u(y)-\frac{|x-y|^2}{2\epsilon}\right).\end{equation}
It is worth noting that $u^{\epsilon}_{E}=-(-u)_{\epsilon,E}$.
\end{definition}

 \begin{lemma}[\cite{VP}, Lemma A.1, A.2]\label{U:Lemma2.1} Let $\Omega$ be a domain of $\mathbb{R}^{n}$. Assume that $u:{\Omega}\to \mathbb{R}$ is bounded and lower semicontinuous and that $u_{\epsilon, E}$  is defined as in \eqref{eq:4}.
The following assertions hold.

$(1)$ The sequence $\{u_{\epsilon,E}\}$ is increasing  and converges pointwise to $u$ in $\Omega$;

$(2)$  There exists $r(\epsilon)>0$ such that $u_{\epsilon,E}$ can be written as
 \begin{equation}\label{U:eq:59}
 u_{\epsilon,E}(x):=\mathop{\inf }\limits_{y\in { \Omega \cap B(x,{r(\epsilon)})}}\left(u(y)+\frac{|x-y|^2}{2\epsilon}\right),\end{equation}
 where $r(\epsilon)\to 0$, as $\epsilon\to 0$, and $B(x,{r(\epsilon)})$ is a Euclidean ball  with $x$ as  center and $r(\epsilon)$ as  radius;

$(3)$ $\displaystyle u_{\epsilon,E}(x)-\frac{|x|^2}{2\epsilon}$ is concave in $\Omega_{r(\epsilon),E}$,  where
\begin{equation}\label{U:eq:20}\Omega_{r(\epsilon),E}=\{x\in \Omega \ \big|\ |x-y|>r(\epsilon),\  \text{for\ all}\  y\in \partial \Omega\};\end{equation}
\end{lemma}
When $\Omega$ is bounded and $u\in C(\overline{\Omega})$,    we state the following property.

\begin{lemma}[\cite{LMMA}, Lemma A.2]\label{Lemma1.2}
Let $\Omega$ be  a bounded domain  of $\mathbb{R}^{n}$. Assume that  $u \in C(\overline{\Omega})$ and that  $u^{\epsilon}_{E}$ is defined as in \eqref{eq:14}. The following assertions hold. \\

$(1)$ $u^{\epsilon}_{E}$ is Lipschitz continuous on $\Omega $ and $u^{\epsilon}_{E}\rightarrow u$ as $\epsilon \downarrow 0$ uniformly on $\overline{\Omega }$.

$(2)$ There is a measurable function $M: \Omega  \rightarrow {S}^n$ such that \begin{equation}\label{eq:22}u^{\epsilon}_{E}(y)=u^{\epsilon}_{E}(x)+\left\langle \nabla u^{\epsilon}_{E}(x), y-x\right\rangle+\frac{1}{2}\langle M(x)(y-x), y-x\rangle+o\left(|x-y|^2\right) \ \text{a.e.} \ x \in \Omega ,\end{equation}

$(3)$ $M(x) \geq-(1 / \epsilon) I \ \text{a.e.} \ \text{in} \ \Omega .$

$(4)$ If ${(u^{\epsilon}_{E})}_\eta$ is a standard mollification of $u^{\epsilon}_{E}$, then $\nabla^2 {(u^{\epsilon}_{E})}_\eta(x) \geq-(1 / \epsilon) I$ and
$$
\nabla^2 {(u^{\epsilon}_{E})}_\eta(x) \rightarrow M(x) \text { a.e. in } \Omega \text { as } \eta \rightarrow 0 .
$$
\end{lemma}
For these and further properties, see \cite{LMMA}  and \cite{VP}.

 \begin{definition}[\cite{LMMA}]\label{Define2.1}
For a bounded domain $\Omega\subset\mathbb{R}^n$ and  a function $u:\Omega\rightarrow \mathbb{R}$, we  define
$$ \Gamma^{+}(u,\Omega)=\{ x\in\Omega:\exists \xi  \  \text{such} \ \text{that} \ u(y)\leq u(x)+\left\langle \xi,y-x\right\rangle \ \forall y\in \Omega \}$$
$$ \Gamma_{r}^{+}(u,\Omega)=\{ x\in\Omega:\exists \xi \in {B(0,r) }\  \text{such} \ \text{that} \ u(y)\leq u(x)+\left\langle \xi,y-x\right\rangle \ \forall y\in \Omega\}$$\end{definition}

\begin{lemma}[\cite{LMMA}, Lemma A.1] \label{lemma1.3} Suppose $\Omega$ is a bounded domain  of $\mathbb{R}^{n}$.
Let $u_j$, $j = 1, 2, \dots$ be functions defined on sets $\Omega_j$, where the $\Omega_j$ are open and increase to $\Omega$; that is $\Omega_j \subset \Omega_{j+1}$ and $\bigcup \Omega_j = \Omega$. Let $u_j$ converge uniformly to a continuous function $u$ on each $\Omega_m$. Then we have
$(1)$ $\displaystyle \limsup_{j \to \infty} \Gamma^+(u_j, \Omega_j) \subset \Gamma^+(u, \Omega)$; $(2)$  $\displaystyle \limsup_{j \to \infty} \left| \Gamma^+(u_j, \Omega_j) \right| \le \left| \Gamma^+(u, \Omega) \right|$; $(3)$  $\displaystyle\limsup_{j \to \infty} \Gamma_r^+(u_j, \Omega_j) \subset \Gamma_r^+(u, \Omega)$.

\end{lemma}
\section{ABP estimate for cone degenerate equations}

In this section, we provide the proof of Theorem \ref{T1} and  obtain
the ABP estimate  for the viscosity solutions to cone degenerate quasilinear elliptic equations \eqref{eq:11}. Prior to the proof,  we present the definition and fundamental properties of the sup/inf-convolution  with respect to the cone metric.

%\begin{equation}\label{H8}
%F(x,\nabla_\mathbb{M}u,\nabla_\mathbb{M}^2u)=0
%\end{equation}

\begin{definition}[Sup/Inf-convolution]\label{define3.3}\label{U:def-2}Let $V$ be a domain of  $ \mathbb{B}$ and let $u$ be a bounded  function defined on $V$.
We define the inf-convolution of  u as
 \begin{equation}\label{U:eq:95}
 u_{\epsilon}(t,x):=\mathop{\inf }\limits_{(s,y)\in V}\left(u(s,y)+\frac{|(t,x)-(s,y)|_{\mathbb{B}}^2}{2\epsilon}\right),\end{equation}
and the sup-convolution of  u as
\begin{equation}\label{eq:3}
u^{\epsilon}(t,x)=\sup _{(s,y) \in V }\left(u(s,y)-\frac{|(t,x)-(s,y)|_{\mathbb{B}}^2}{2 \epsilon}\right) .
\end{equation}
It is worth noting that $u^{\epsilon}=-(-u)_{\epsilon}$.
\end{definition}

\begin{corollary}\label{U:lemma 6.2}
Let $V$ be a domain of  $ \mathbb{B}$. Assume that $u:V\to \mathbb{R}$ is bounded and lower semicontinuous and that $u_{\epsilon}$ is defined as in \eqref{U:eq:95}.
The following assertions hold.

$(1)$ The sequence $\{u_{\epsilon}\}$ is increasing  and converges pointwise to $u$ in $V$;

$(2)$ There exists $r(\epsilon)>0$ such that $u_{\epsilon}$ can be written as
 \begin{equation}\label{U:eq:108}
 u_{\epsilon}(t,x):=\mathop{\inf }\limits_{(s,y)\in {V \cap B_{\mathbb{B}}((t,x),{r(\epsilon)})}}\left(u(s,y)+\frac{|(t,x)-(s,y)|_{\mathbb{B}}^2}{2\epsilon}\right),\end{equation}
 where $r(\epsilon)\to 0$, as $\epsilon\to 0$, and $B_{\mathbb{B}}((t,x),{r(\epsilon)})$ is a cone ball  with $(t,x)$ as  center and $r(\epsilon)$ as  radius;

$(3)$ $u_{\epsilon}(t,x)-\frac{|(\ln t,x)|^2}{2\epsilon}$ is concave in $V_{r(\epsilon)}$ about $(\ln t,x)$,  where \begin{equation}\label{U:eq:82}V_{r(\epsilon)}=\{(t,x)\in  V\ \big{|}\ |(t,x)-(s,y)|_{\mathbb{B}}>r(\epsilon),\ \text{for all}\ (s,y)\in \partial  V \};\end{equation}

\end{corollary}

\begin{proof}We take (3) as an example to conduct the proof, and the remaining proofs are analogous.
Let $$a=\ln t,\   \overset{T}{}V=\{(a,x): (t,x)\in V \}.$$  Then  $\overset{T}{}V$ is a domain of  $ \mathbb{R}^{n}$. Let
$\partial_{E}  (\overset{T}{}V)$
 denote the boundary of
$\overset{T}{}V$
in the sense of  the Euclidean metric. By \eqref{U:eq:20} and \eqref{U:eq:82}, we have \begin{equation}\label{U:eq:25}\begin{aligned}(\overset{T}{}V)_{r(\epsilon),E}=&\{(a,x)\in  \overset{T}{}V\ \big{|}\ |(a,x)-(b,y)|>r(\epsilon),\  \text{for all}\ \ (b,y)\in \partial_{E}  (\overset{T}{}V)\}\\
=&\{(a,x): (t,x)\in V\   \text{and}\  |(t,x)-(s,y)|_{\mathbb{B}}>r(\epsilon),\  \text{for all}\  (s,y)\in \partial V\}\\=&\{(a,x): (t,x)\in V_{r(\epsilon)} \} \end{aligned}\end{equation} with $b=\ln s$.  Set
    \begin{equation}\label{U:eq:21}\overset{T}{}u(a,x)=u(t,x), \ \overset{T}{}(u_{\epsilon})(a,x)=u_{\epsilon}(t,x).\end{equation}
By \eqref{U:eq:59}, \eqref{U:eq:108}, \eqref{U:eq:21} and Definition \ref{U:cone 9}, we  easily obtain
\begin{equation}\label{U:eq:23}\begin{aligned}
 \overset{T}{}(u_{\epsilon})(a,x)&=u_{\epsilon}(t,x)=\mathop{\inf }\limits_{(s,y)\in { V \cap B_{\mathbb{B}}((t,x),{r(\epsilon)})}}\left(u(s,y)+\frac{|(t,x)-(s,y)|_{\mathbb{B}}^2}{2\epsilon}\right)\\ &=\mathop{\inf }\limits_{(b,y)\in { \overset{T}{}V \cap B((a,x),{r(\epsilon)})}}\left(\overset{T}{}u(b,y)+\frac{|(a,x)-(b,y)|^2}{2\epsilon}\right)=({\overset{T}{}u})_{\epsilon,E}(a,x)
 \end{aligned}\end{equation} with $b=\ln s$.
 By applying Lemma \ref{U:Lemma2.1}   to $({\overset{T}{}u})_{\epsilon,E}(a,x)$ on  $ \overset{T}{}V $, it follows that $\displaystyle({\overset{T}{}u})_{\epsilon,E}(a,x)-\frac{|(a,x)|^2}{2\epsilon}$ is concave in $(\overset{T}{}V)_{r(\epsilon),E}$.  That is,
 $\displaystyle u_{\epsilon}(t,x)-\frac{|(\ln t,x)|^2}{2\epsilon}$ is concave in $V_{r(\epsilon)}$ about $(\ln t,x)$.
\end{proof}
Similarly, when $V$ is a bounded domain of $\mathbb{B}$ and $u\in C(\overline{V})$,  by Lemma \ref{Lemma1.2}, we obtain the following Corollary.
\begin{corollary}\label{corollary3.1}
 Let $V$ be a bounded domain of $\mathbb{B}$ in the sense of cone distance. Assume that $u\in C(\overline{V})$ and that $u^{\epsilon}$ is  defined as in \eqref{eq:3}.  Assume that $u_\eta^{\epsilon}$ is the mollification  of $u^{\epsilon}$ in the sense of the cone distance.  The following assertions hold.

 $(1)$ $u^{\epsilon}$ is Lipschitz continuous on $V $ with respect to $(\ln t,x)$ and $u^{\epsilon}\rightarrow u$ as $\epsilon \downarrow 0$ uniformly on $\overline{V}$.

$(2)$ There is a measurable function $M: V  \rightarrow {S}^n$ such that \begin{equation}\label{eq:26}\begin{aligned}u^{\epsilon}(s,y)=&u^{\epsilon}(t,x)+\left\langle \nabla_{\mathbb{B}} u^{\epsilon}(t,x), \begin{pmatrix}
\ln s-\ln t\\ y-x\end{pmatrix} \right\rangle+\frac{1}{2}\left\langle M(t,x)\begin{pmatrix}
\ln s-\ln t\\ y-x\end{pmatrix}, \begin{pmatrix}
\ln s-\ln t\\ y-x\end{pmatrix}\right\rangle\\+&o\left(|(t,x)-(s,y)|_{\mathbb{B}}^2\right) \ \text{a.e.} \ (t,x) \in V ,\end{aligned}\end{equation}

$(3)$ $M(t,x) \geq-(1 / \epsilon) I \ \text{a.e.}  \ (t,x)\in V.$

$(4)$ If $u_\eta^{\epsilon}$ is a mollification of $u^{\epsilon}$ in the sense of  cone distance, then $\nabla^{2}_{\mathbb{B}} u_\eta^{\epsilon} \geq-(1 / \epsilon) I$ and
$$
\nabla^{2}_{\mathbb{B}} u_\eta^{\epsilon}  \rightarrow M(t,x) \text { a.e. in } V \text { as } \eta \rightarrow 0 .
$$
\end{corollary}
\begin{proof}We take (2) as an example to conduct the proof, and the remaining proofs are analogous.    Let \begin{equation}\label{eq:25}a=\ln t,\   \overset{T}{}V=\{(a,x): (t,x)\in V \}, \  \overset{T}{}u(a,x)=u(t,x), \ \overset{T}{}(u^{\epsilon})(a,x)=u^{\epsilon}(t,x).\end{equation}
Analogously to \eqref{U:eq:23}, we obtain  \begin{equation}\label{eq:23}\overset{T}{}(u^{\epsilon})(a,x)=u^{\epsilon}(t,x)=({\overset{T}{}u})^{\epsilon}_{E}(a,x). \end{equation}
  By  Lemma \ref{Lemma1.2}, we obtain that \eqref{eq:22} holds for $({\overset{T}{}u})^{\epsilon}_{E}(a,x)$ on ${\overset{T}{}V}$.
  Since
$$\partial_a (\overset{T}{}(u^{\epsilon}))=\partial_t u^{\epsilon} \cdot e^a=t\partial_t u^{\epsilon}, \
    \partial_x (\overset{T}{}(u^{\epsilon}))=\partial_x u^{\epsilon},
   $$
$$
\partial^2_a (\overset{T}{}(u^{\epsilon}))=\partial_a (t\partial_t u^{\epsilon})=t\partial_t(t \partial_t u^{\epsilon})=(t\partial_t)^2u^{\epsilon}, \
\partial^2_x (\overset{T}{}(u^{\epsilon}))=\partial^2_x u^{\epsilon}, $$ $$
\partial_x(\partial_a (\overset{T}{}(u^{\epsilon})))=\partial_x(t\partial_t u^{\epsilon})=\partial_x(t\partial_t u^{\epsilon}),\
\partial_a(\partial_x (\overset{T}{}(u^{\epsilon})))=\partial_a(\partial_x u^{\epsilon})=t\partial_t(\partial_x u^{\epsilon}),
$$
we obtain \begin{equation}\label{eq:24} \nabla (\overset{T}{}(u^{\epsilon}))(a,x)=\nabla_\mathbb{B}u^{\epsilon}(t,x),\nabla^2(\overset{T}{}(u^{\epsilon}))(a,x)=\nabla_\mathbb{B}^2 u^{\epsilon}(t,x).\end{equation} Then \eqref{eq:25},  \eqref{eq:23} and  \eqref{eq:24}   imply that \eqref{eq:26} holds.

 \end{proof}
\begin{Proposition}\label{Lemma5.2}Let $V$ be a domain of $\mathbb{B}$.
Suppose $u:V\to\mathbb{R}$ is bounded in $V$.
%and $f\in C(\mathbb{B})$,
If $u$ is a viscosity subsolution to \eqref{eq:11} in $V$, then there exists $r(\epsilon)>0$ such that $u^{\epsilon}$ defined as in Definition \ref{define3.3} satisfies
 \begin{equation}\label{eq:99}
 div_ \mathbb{B}(|\nabla_ \mathbb{B}u^{\epsilon}|^{p-2}\nabla_ \mathbb{B}u^{\epsilon})
     +(n-p)|\nabla_ \mathbb{B}u^{\epsilon}|^{p-2}(t\partial_t u^{\epsilon})\geq (t^pf(t,x))_{\epsilon}
      \end{equation}
     a.e. in
     \begin{equation}\label{eq:82}
  V_{r(\epsilon)}=\{(t,x)\in  V\ \big{|}\ |(t,x)-(s,y)|_{\mathbb{B}}>{r(\epsilon)},\ \text{for all}\ (s,y)\in \partial V \},\end{equation} where $r(\epsilon)\to 0$, as $\epsilon\to 0$,
      and $$  (t^pf(t,x))_{\epsilon}=\inf\{ s^pf(s,y)\ \big|\ |(t,x)-(s,y)|_{\mathbb{B}} <  r(\epsilon)\}.$$
\end{Proposition}
\begin{proof}
Because $u$ is bounded and upper semicontinuous, we apply  Corollary \ref{U:lemma 6.2} to $-u$ on $V$ and obtain
 \begin{equation}\label{U:eq:88}
 u^{\epsilon}(t,x):=\mathop{\sup}\limits_{(s,y)\in { V \cap B_{\mathbb{B} }((t,x),{r(\epsilon)})}}\left(u(s,y)-\frac{|(t,x)-(s,y)|_{\mathbb{B}}^2}{2\epsilon}\right).\end{equation}
For any $\phi\in C^2(V_{r(\epsilon)})$, suppose that $u^{\epsilon}-\phi$ has a local maximum at $(t_0,x_0)\in V_{r(\epsilon)}$. And then there exists a $r>0$ such that  $B_{\mathbb{B} }((t_0,x_0),r)\Subset V_{r(\epsilon)} $  and  that
\begin{equation}\label{U:eq:32}(u^{\epsilon}-\phi)(t,x)\leq (u^{\epsilon}-\phi)(t_0,x_0),\ \ \ \forall (t,x)\in B_{\mathbb{B} }((t_0,x_0),r).\end{equation}

 By \eqref{U:eq:88}, there is a $(s_0,y_0)\in \overline{ B_{\mathbb{B} }((t_0,x_0), {r(\epsilon)})}$
such that
\begin{equation}\label{U:eq:109} u^{\epsilon}(t_0,x_0)\leq u(s_0,y_0)-\frac{|(t_0,x_0)-(s_0,y_0)|_{\mathbb{B} }^2}{2\epsilon}.\end{equation}
For any $(t,x)\in B_{\mathbb{B} }((t_0,x_0),r)$,  we have $\overline {B_{\mathbb{B} }((t,x), {r(\epsilon)})}\subset V$. By $\eqref{eq:3}$, we have
$$u^{\epsilon}(t,x)\geq u(s,y)-\frac{|(t,x)-(s,y)|_{\mathbb{B} }^2}{2\epsilon} $$
for all $(s,y)\in{ \overline {B_{\mathbb{B} }((t,x), {r(\epsilon)})}} $, and then we have
 $$ u(s,y)-\frac{|(t,x)-(s,y)|_{\mathbb{B} }^2}{2\epsilon} -\phi(t,x)\leq u(s_0,y_0)-\frac{|(t_0,x_0)-(s_0,y_0)|_{\mathbb{B} }^2}{2\epsilon}-\phi(t_0,x_0).$$
Choosing  $\displaystyle s=\frac{ts_0}{t_0}$, $y=x+y_0-x_0$ gives that
$$ u(s,y)-\phi(\frac{st_0}{s_0},y-y_0+x_0)\leq  u(s_0,y_0)-\phi(\frac{s_0t_0}{s_0},y_0-y_0+x_0)$$ for all
 $(s,y)\in B_{\mathbb{B} }((s_0,y_0),r)$.
 It implies that $$(s,y)\big|\ \to u(s,y)-\phi(\frac{st_0}{s_0},y-y_0+x_0)$$ has a local maximum at $(s_0,y_0)$.
 Since $u$ is a viscosity subsolution of \eqref{eq:11}, we get
 $$\left(div_ \mathbb{B}(|\nabla_ \mathbb{B}\phi|^{p-2}\nabla_ \mathbb{B}\phi)
     +(n-p)|\nabla_ \mathbb{B}\phi|^{p-2}(t\partial_t \phi)\right)\big|_{(t_0,x_0)}\geq s_0^pf(s_0,y_0) $$
By the continuity of $f$,  we deduce that
   $$\left(div_ \mathbb{B}(|\nabla_ \mathbb{B}\phi|^{p-2}\nabla_ \mathbb{B}\phi)
     +(n-p)|\nabla_ \mathbb{B}\phi|^{p-2}(t\partial_t \phi)\right)\big|_{(t_0,x_0)} \geq (t^pf(t,x))_{\epsilon}\big|_{(t_0,x_0)} , $$
    that is, $u^{\epsilon}$ is a viscosity subsolution of \eqref{eq:99}
     in $V_{r(\epsilon)}$.
By  Corollary \ref{U:lemma 6.2},  we know $u^{\epsilon}$  is twice differentiable a.e. in $V_{r(\epsilon)}$. Then \eqref{eq:99} holds  a.e. in $V_{r(\epsilon)}$.

\end{proof}

\begin{proof}[\textbf{Proof of Theorem \ref{T1}}]
It suffices to treat the subsolution case.  For any fixed $\delta\in (0,1)$, we  define \begin{equation}\label{eq:18}V=(\delta,1)\times X.\end{equation} It is obvious that  the domain $V\subset \mathbb{B}$ is  bounded in the sense of cone distance.  Let $u^{\epsilon}(t,x)$ be defined in \eqref{eq:3},
and $u^{\epsilon}_{\eta}$ be  a mollification of $u^{\epsilon}$ in the sense of  cone distance.   Since $u^{\epsilon}$ is continuous on $\mathbb{R}^{n}_{+}$,  $u^{\epsilon}_{\eta}\to u^{\epsilon} $ uniformly in $\overline{V}$. Since $u\in C(\overline{V})$, by Corollary \ref{corollary3.1}, we have  $u^{\epsilon}\to u$ uniformly in $\overline{V}$.  Let $\displaystyle \operatorname {diam}(\mathbb{B})=\sup_{\left((t,x),(s,y)\right)\in \mathbb{B}\times\mathbb{B}}|(t,x)-(s,y)|$  and
\begin{equation}\label{eq:13}
r_0=\frac{\displaystyle\sup _{V} u-\displaystyle\sup _{\partial V} u^{+}}{\operatorname{diam}(\mathbb{B})} .
\end{equation}
If $r_0\leq 0$, then \begin{equation}\label{eq:5}{\displaystyle\sup _{V} u-\displaystyle\sup _{\partial V} u^{+}}\leq 0.
\end{equation}

Next we   treat the case  $r_0>0$.  Before detailed analysis, we first present two claims.

Claim 1: Define \begin{equation}\label{eq:38}U:= \{(t,x)\in V \ | \ u(t,x)>0\}.\end{equation} For any $0<r<r_0$,  there exists a closed set $G\Subset V$ such that when $\eta$ and $\epsilon$ are small enough,  $\Gamma_{r}^{+}(u^{\epsilon}_{\eta},V)\Subset G\Subset U$.

%For $(t,x)\in {\Gamma_{r}^{+}(u,V)}$, by Definition \ref{Define2.1}, there exists a $\xi\in {B(0,r)}$ such that
%$$ u(s,y)\leq u(t,x)+\left\langle \xi,(s-t,y-x)\right\rangle \ \forall (s,y)\in V.$$
%Since $r<r_0$,  it follows that
%$$
%\begin{aligned}
%\sup _{V} u-u(t,x) & \leq |\xi| \operatorname{diam}(\mathbb{B}) \leq r \operatorname{diam}(\mathbb{B})
% <r_0 \operatorname{diam}(\mathbb{B})=\sup _{V} u-\displaystyle\sup _{\partial V} u^{+}.
%\end{aligned}
%$$
%Then $u(t,x)-\displaystyle\sup _{\partial V} u^{+}\geq (r_0-r)\operatorname{diam}(\mathbb{B}),$  which implies that $\Gamma_{r}^{+}(u,V) \Subset U.$

For $(t,x)\in {\Gamma_{r}^{+}(u^{\epsilon}_{\eta},V)}$, by Definition \ref{Define2.1}, there exists a $\xi\in {B(0,r)}$ such that
$$ u^{\epsilon}_{\eta}(s,y)\leq u^{\epsilon}_{\eta}(t,x)+\left\langle \xi,(s-t,y-x)\right\rangle \ \forall (s,y)\in V.$$
It follows that
\begin{equation}\label{eq:36}
\begin{aligned}
\sup _{V} u^{\epsilon}_{\eta}-u^{\epsilon}_{\eta}(t,x) & \leq |\xi| \operatorname{diam}(\mathbb{B}) < r \operatorname{diam}(\mathbb{B}).
\end{aligned}
\end{equation}
By the above uniform convergence results, there exists
$\epsilon_0>0$ such that, for every $0<\epsilon\leq\epsilon_0$,
there exists $\eta_0(\epsilon)>0$ such that, for all
$0<\eta\leq\eta_0(\epsilon)$,
\begin{equation}\label{eq:37}|(u^{\epsilon}_{\eta}-u)(t,x)|\leq (r_0- r)\operatorname{diam}(\mathbb{B}) /4 \  \ \forall (t,x) \in \  \overline{V}.\end{equation}
Combining  \eqref{eq:36}  with \eqref{eq:37},   for $(t,x)\in {\Gamma_{r}^{+}(u^{\epsilon}_{\eta},V)}$, we obtain
$$\begin{aligned}u(t,x)\geq& u^{\epsilon}_{\eta}(t,x)- (r_0- r)\operatorname{diam}(\mathbb{B}) /4 \geq \sup _{V} u^{\epsilon}_{\eta}- r \operatorname{diam}(\mathbb{B})- (r_0- r)\operatorname{diam}(\mathbb{B}) /4 \\ \geq&  \sup _{V} u- (r_0- r)\operatorname{diam}(\mathbb{B}) /2 - r \operatorname{diam}(\mathbb{B}) \geq   \displaystyle\sup _{\partial V} u^{+} + (r_0- r)\operatorname{diam}(\mathbb{B}) /2.\end{aligned}$$
Thus there exists a closed set $G\Subset U$ such that when $\eta$ and $\epsilon$ are small enough,  $\Gamma_{r}^{+}(u^{\epsilon}_{\eta},V)\Subset G\Subset U$.

Claim 2: For any $0<r<r_0$,  when $\eta$ and $\epsilon$ are small enough, \begin{equation}\label{eq:1}B(0,r)= \{ \nabla_{\mathbb{B}}u^{\epsilon}_{\eta}\left(t,x\right)\mathrm{diag}(1/t, 1, \dots, 1) \big|\ \   (t,x)\in\Gamma_{r}^{+}(u^{\epsilon}_{\eta},V)\}. \end{equation}
   In addition,   for $(t,x)\in\Gamma_{r}^{+}(u^{\epsilon}_{\eta},V)$,  \begin{equation}\label{eq:6} \nabla^2_{\mathbb{B}} u^{\epsilon}_{\eta}(t,x)-\mathrm{diag}(\left(( t\partial_{t})u^{\epsilon}_{\eta}\right)(t,x), 0, \dots, 0)
 \leq 0 .\end{equation}

Firstly,  we prove that $ \{ \nabla_{\mathbb{B}}u^{\epsilon}_{\eta}\left(t,x\right)\mathrm{diag}(1/t, 1, \dots, 1)  \big|\ \   (t,x)\in\Gamma_{r}^{+}(u^{\epsilon}_{\eta},V)\} \subset B(0,r).$ By Definition \ref{Define2.1},  for any $(t,x)\in \Gamma_{r}^{+}(u^{\epsilon}_{\eta},V)\subset V$, there exists $\xi\in B(0,r) $ such that
$$u^{\epsilon}_{\eta}(s,y)-u^{\epsilon}_{\eta}(t,x) \leq \langle \xi, (s-t,y-x)\rangle, \ \ \forall \ (s,y)\in V.$$
That is,
\begin{equation}\label{eq:39}u^{\epsilon}_{\eta}(s,y)- \langle \xi, (s,y)\rangle\leq u^{\epsilon}_{\eta}(t,x) - \langle \xi, (t,x)\rangle, \ \ \forall \ (s,y)\in V.\end{equation}
Then we obtain $\displaystyle \nabla_{\mathbb{B}}u^{\epsilon}_{\eta}(t,x)=(t\xi_1,\xi_2,\cdots,\xi_n),$ which implies that $$\nabla_{\mathbb{B}}u^{\epsilon}_{\eta}(t,x)\mathrm{diag}(1/t, 1, \dots, 1) =\xi\in B(0,r). $$

Secondly,  we prove that $ B(0,r) \subset \{ \nabla_{\mathbb{B}}u^{\epsilon}_{\eta}\left(t,x\right)\mathrm{diag}(1/t, 1, \dots, 1)  \big|\ \   (t,x)\in\Gamma_{r}^{+}(u^{\epsilon}_{\eta},V)\} .$ For any $0<r<r_0$,
 by the above uniform convergence results,
there exists $\epsilon_0'>0$ such that, for every
$0<\epsilon\leq\epsilon_0'$, there exists $\eta_0'(\epsilon)>0$
such that, for all $0<\eta\leq\eta_0'(\epsilon)$,
 $$
r<\left({\displaystyle\sup _{V} u^{\epsilon}_{\eta}-\displaystyle\sup _{\partial V} \left(u^{\epsilon}_{\eta}\right)^{+}}\right)/{\operatorname{diam}(\mathbb{B})} .
$$
 Let $\xi \in B(0,r)$ and $(t,x)$ be a maximum point of $u^{\epsilon}_{\eta}(s,y)-\langle \xi, (s,y) \rangle$ on $\overline{V}$. Then
\begin{equation}\label{eq:19}
u^{\epsilon}_{\eta}(s,y)-u^{\epsilon}_{\eta}(t,x) \leq \langle \xi, (s-t,y-x)\rangle, \ \ \forall \ (s,y)\in \overline{V}.
\end{equation}
It follows that
$
\displaystyle \sup _{V} u^{\epsilon}_{\eta}-u^{\epsilon}_{\eta}(t,x)  \leq |\xi| \operatorname{diam}(\mathbb{B}) < r \operatorname{diam}(\mathbb{B})
<\sup _{V} u^{\epsilon}_{\eta}-\displaystyle\sup _{\partial V} \left(u^{\epsilon}_{\eta}\right)^{+},
$
and then
\begin{equation}\label{eq:34}\displaystyle \displaystyle\sup _{\partial V} \left(u^{\epsilon}_{\eta}\right)^{+}<u^{\epsilon}_{\eta}(t,x).\end{equation} Therefore, by \eqref{eq:19} and \eqref{eq:34}, it follows that $(t,x)\in\Gamma_{r}^{+}(u^{\epsilon}_{\eta},V)\subset V$. Thus,
$$\nabla_{\mathbb{B}}u^{\epsilon}_{\eta}(t,x)=(t\xi_1,\xi_2,\cdots,\xi_n), $$ which means that $\xi=\nabla_{\mathbb{B}}u^{\epsilon}_{\eta}(t,x)\mathrm{diag}(1/t, 1, \dots, 1) .$

Finally, when $(t,x)\in \Gamma_{r}^{+}(u^{\epsilon}_{\eta},V),$ \eqref{eq:39} implies

\begin{equation}\label{eq:2} \nabla^2_{\mathbb{B}}u^{\epsilon}_{\eta}(t,x)- \mathrm{diag}(t\xi_1, 0, \dots, 0)\leq 0.\end{equation}
  From  \eqref{eq:1}  and \eqref{eq:2}, it follows  that  $\displaystyle \nabla^2_{\mathbb{B}} u^{\epsilon}_{\eta}(t,x)-\mathrm{diag}\left( t\partial_{t}u^{\epsilon}_{\eta}(t,x), 0, \dots, 0\right)
 \leq 0.$ We have thus completed the proof of Claim 2.

By Claim 1, there exists a closed set $G\Subset U:= \{(t,x)\in V \ | \ u(t,x)>0\}$ such that $\Gamma_{r}^{+}(u^{\epsilon}_{\eta},V)\Subset G $.
According to \eqref{eq:1}, for any $\kappa > 0$, under the change of variables $\nabla_{\mathbb{B}}  u^{\epsilon}_{\eta}(t,x)=(t\xi_1,\xi_2,\cdots,\xi_n) $, we can deduce that
\begin{equation}\label{eq:31}
\begin{aligned}
&\int_{B(0,r)}\left(|\xi|^{\frac{n}{n-1}}+\kappa^{\frac{n}{n-1}}|\xi|^{\frac{-(p-2)n} {n-1}} \right)^{1-n} d \xi\\ \leq   & \int_{\Gamma_{r}^{+}(u^{\epsilon}_{\eta},V)}\bigg(\left|\nabla_{\mathbb{B}}u^{\epsilon}_{\eta}(t,x)\mathrm{diag}(1/t, 1, \dots, 1) \right|^{\frac{n}{n-1}}\\ &+\kappa^{\frac{n}{n-1}}\left|\nabla_{\mathbb{B}}u^{\epsilon}_{\eta}(t,x)\mathrm{diag}(1/t, 1, \dots, 1) \right|^{\frac{-(p-2)n} {n-1}}\bigg)^{1-n} \left|\operatorname{det } A\left(u_{\eta}^{\epsilon}\right)\right| \frac{dt}{t}dx \\ =& \int_{G}\left(\left|\nabla_{\mathbb{B}}u^{\epsilon}_{\eta}(t,x)\mathrm{diag}(1/t, 1, \dots, 1) \right|^{\frac{n}{n-1}}+\kappa^{\frac{n}{n-1}}\left|\nabla_{\mathbb{B}}u^{\epsilon}_{\eta}(t,x)\mathrm{diag}(1/t, 1, \dots, 1) \right|^{\frac{-(p-2)n} {n-1}}\right)^{1-n}\\ &\cdot 1_{\Gamma_{r}^{+}(u^{\epsilon}_{\eta},V)}\left|\operatorname{det} A \left(u_{\eta}^{\epsilon}\right)\right| \frac{dt}{t}dx,
\end{aligned}
\end{equation}
where the operator $A$ is defined as \begin{equation}\label{eq:35} A\left(u_{\eta}^{\epsilon}\right)=\begin{pmatrix}
        \frac{\left(t\partial_{t}\right)^2-t\partial_{t}}{t}&
      ( t\partial_{t})\partial_{{x}_1}&\cdots&  ( t\partial_{t})\partial_{{x}_{n-1}}\\
       \frac{\partial_{{x}_1}( t\partial_{t})}{t}& \partial_{{x}_1}^2&\cdots&\partial_{{x}_1}\partial_{{x}_{n-1}}\\
       \vdots &\vdots &\ddots &\vdots \\
     \frac{\partial_{{x}_{n-1}}( t\partial_{t})}{t}& \partial_{{x}_{n-1}}\partial_{{x}_1} &\cdots& \partial_{{x}_{n-1}}^2
    \end{pmatrix}u^{\epsilon}_{\eta}.\end{equation}

  By Corollary \ref{corollary3.1}, the following formulas hold a.e. on
 $G\Subset U$, where $U$ is defined in \eqref{eq:38}.
  \begin{equation}\label{eq:7}\begin{aligned}
    |\operatorname{det} A  \left(u_{\eta}^{\epsilon}\right)|&= \frac{1}{t}|\operatorname{det} \left(\nabla^2_{\mathbb{B}} u^{\epsilon}_{\eta}-\mathrm{diag}\left(t\partial_{t}u^{\epsilon}_{\eta}, 0, \dots, 0\right)\right)|\\ &=\frac{1}{t}\left|\operatorname{det }\left(\nabla_{\mathbb{B}}^2u_{\eta}^{\epsilon}-\begin{pmatrix}
        1\\
       \mathbf{0}
    \end{pmatrix}\nabla_{\mathbb{B}}u_{\eta}^{\epsilon}\begin{pmatrix}
        1&
      \mathbf{0}\\
       \mathbf{0}&\mathbf{0}
    \end{pmatrix}\right)\right| \\&\to \frac{1}{t}\left|\operatorname{det  }\left(\nabla_{\mathbb{B}}^2u^{\epsilon}-\begin{pmatrix}  1\\
       \mathbf{0}
    \end{pmatrix}\nabla_{\mathbb{B}}u^{\epsilon}\begin{pmatrix}
        1&
      \mathbf{0}\\
       \mathbf{0}& \mathbf{0}
    \end{pmatrix}\right)\right| =|\operatorname{det} A \left(u^{\epsilon}\right)|.
    \end{aligned}\end{equation}

By Corollary \ref{corollary3.1}, we have that $ -I/\epsilon\leq  \nabla_{\mathbb{B}}^2u_{\eta}^{\epsilon}$ and that $  \nabla_{\mathbb{B}}u_{\eta}^{\epsilon}$ is bounded in $\Gamma_{r}^{+}(u^{\epsilon}_{\eta},V)$. Combining \eqref{eq:6} and \eqref{eq:7},  we have
\begin{equation}\label{eq:28}\left|\operatorname{det} A \left(u_{\eta}^{\epsilon}\right)\right|\leq C/t \ \ \text{in} \ \ \Gamma_{r}^{+}(u^{\epsilon}_{\eta},V).\end{equation}
 By Fatou's Lemma and Lemma \ref{lemma1.3}, we conclude that  \eqref{eq:31} also holds with $u^{\epsilon}$ in place of $u_{\eta}^{\epsilon}$. That is, as $\eta\to 0,$ we have
\begin{equation}\label{eq:9}
\begin{aligned}
&\int_{B(0,r)}\left(|\xi|^{\frac{n}{n-1}}+\kappa^{\frac{n}{n-1}}|\xi|^{\frac{-(p-2)n} {n-1}} \right)^{1-n} d \xi
\\ \leq   & \int_{G}\left(\left|\nabla_{\mathbb{B}}u^{\epsilon}(t,x)\mathrm{diag}(1/t, 1, \dots, 1) \right|^{\frac{n}{n-1}}+\kappa^{\frac{n}{n-1}}\left|\nabla_{\mathbb{B}}u^{\epsilon}(t,x)\mathrm{diag}(1/t, 1, \dots, 1) \right|^{\frac{-(p-2)n} {n-1}}\right)^{1-n}\\  & \cdot 1_{\displaystyle \limsup_{\eta \to 0} \Gamma_{r}^{+}(u^{\epsilon}_{\eta},V)} \left|\operatorname{det} A\left(u^{\epsilon}\right)\right| \frac{dt}{t}dx.
\end{aligned}
\end{equation}
By \eqref{eq:7} and  \eqref{eq:28}, we have $1_{\displaystyle \limsup_{\eta \to 0} \Gamma_{r}^{+}(u^{\epsilon}_{\eta},V)} \left|\operatorname{det } A\left(u^{\epsilon}\right)\right|\leq C/t$ a.e. in $G$. Then when $|\nabla_{\mathbb{B}} u^{\epsilon}|$ vanishes,  the right of \eqref{eq:9} vanishes. Therefore, we consider
the points where $|\nabla_{\mathbb{B}} u^{\epsilon}|$ does not vanish.
% ${\displaystyle \limsup_{\eta \to 0} \Gamma_{r}^{+}(u^{\epsilon}_{\eta},V)} \subset \Gamma_{r}^{+}(u^{\epsilon},V) \Subset U_{r(\epsilon)}$.
We define the operator $A'$ by  $$ A'\left(u^{\epsilon}\right)=\begin{pmatrix}
{\left(t\partial_{t}\right)^2-t\partial_{t}}&
      ( t\partial_{t})\partial_{{x}_1}&\cdots&  ( t\partial_{t})\partial_{{x}_{n-1}}\\
     {\partial_{{x}_1}( t\partial_{t})}& \partial_{{x}_1}^2&\cdots&\partial_{{x}_1}\partial_{{x}_{n-1}}\\
       \vdots &\vdots &\ddots &\vdots \\
 {\partial_{{x}_{n-1}}( t\partial_{t})}& \partial_{{x}_{n-1}}\partial_{{x}_1} &\cdots& \partial_{{x}_{n-1}}^2
    \end{pmatrix}u^{\epsilon} .$$ We see that
\begin{equation}\label{eq:8}\nabla_{\mathbb{B}}^{2}u^{\epsilon}=A'(u^{\epsilon})+\operatorname{diag}(t\partial_{t}u^{\epsilon}, 0, \dots, 0).\end{equation}
     Since  $u\in C(\overline{\mathbb{B}}\cup (\{0\}\times \overline{X}))$ is a  viscosity subsolution of \eqref{eq:11} on $U:= \{(t,x)\in V \ | \ u(t,x)>0\}$, by  Proposition \ref{Lemma5.2}, we have  that the  formula \eqref{eq:99} holds a.e. on $ U_{r(\epsilon)}$,  defined in  \eqref{eq:82}.
 Substituting \eqref{eq:8} into \eqref{eq:99} and using \eqref{eq:56}, we obtain that
$$tr(Q(u^{\epsilon})A'(u^{\epsilon}))+(n-p+1)(t\partial_{t} u^{\epsilon})+(p-2)\frac{(t\partial_{t} u^{\epsilon})^3}{|\nabla_\mathbb{B}u^{\epsilon}|^2}\geq\frac{({t}^{p}f)_{\epsilon}}{|\nabla_\mathbb{B}u^{\epsilon}|^{p-2}}, \ \ \text{on}\ U_{r(\epsilon)} .$$
  For $(t,x)\in {\Gamma^{+}(u^{\epsilon},V)}$, by Definition \ref{Define2.1}, there exists a $\xi$ such that
$$ u^{\epsilon}(s,y)\leq u^{\epsilon}(t,x)+\left\langle \xi,(s-t,y-x)\right\rangle \ \forall (s,y)\in V.$$ By  Corollary \ref{U:lemma 6.2},  we know $u^{\epsilon}$  is twice differentiable a.e. in $V_{r(\epsilon)}$. Then we have  $\nabla_{\mathbb{B}}u^{\epsilon}(t,x)=(t\xi_{1},\xi_{2},\cdots, \xi_{n})$ and  $\nabla_{\mathbb{B}}^{2}u^{\epsilon}(t,x)-\operatorname{diag}(t\xi_{1}, 0, \dots, 0)\leq \textbf{0}$ a.e. in ${\Gamma^{+}(u^{\epsilon},V)}$.
 Thus $\displaystyle A'(u^{\epsilon})\leq \textbf{0}$ a.e. in ${\Gamma^{+}(u^{\epsilon},V)}$.  Remark \ref{R1} implies that
\begin{equation}\label{eq:40}|tr(A'(u^{\epsilon}))|\leq \frac{({t}^{p}f)_{\epsilon}^{-}}{|\nabla_\mathbb{B}u^{\epsilon}|^{p-2}}+(|n-p+1|+p-2)|t\partial_{t} u^{\epsilon}|, \ \text{a.e. on}\ U_{r(\epsilon)}\cap{\Gamma^{+}(u^{\epsilon},V)}. \end{equation}
By Claim 1,  we have that $G\Subset U$.
We recall the definition of $U_{r(\epsilon)}$,  see  \eqref{eq:82}.
$$U_{r(\epsilon)}:=\left\{(t,x)\in  U\ \big{|}\ |(t,x)-(s,y)|_{\mathbb{B}}>{r(\epsilon)},\ \text{for all}\ (s,y)\in \partial  U\right\} .$$
Thus, when $\epsilon$ is sufficiently small,  $G\Subset U_{r(\epsilon)}$.
 By \eqref{eq:40}  and  Lemma \ref{lemma1.3}, \eqref{eq:9} reduces to
\begin{equation}\label{1.12}
\begin{aligned}
 &\int_{B(0,r)}\left(|\xi|^{\frac{n}{n-1}}+\kappa^{\frac{n}{n-1}}|\xi|^{\frac{-(p-2)n} {n-1}} \right)^{1-n} d \xi\\
 \leq & \int_{G}\left(\left|\nabla_{\mathbb{B}}u^{\epsilon}(t,x)\mathrm{diag}(1/t, 1, \dots, 1) \right|^{\frac{n}{n-1}}+\kappa^{\frac{n}{n-1}}\left|\nabla_{\mathbb{B}}u^{\epsilon}(t,x)\mathrm{diag}(1/t, 1, \dots, 1) \right|^{\frac{-(p-2)n} {n-1}}\right)^{1-n}\\& \cdot1_{ \Gamma^{+}(u^{\epsilon},V)}  |\operatorname{det}A'(u^{\epsilon})| \frac{1}{t} \frac{dt}{t}dx \\ \leq & \int_{G}\left(\left|\nabla_{\mathbb{B}}u^{\epsilon}(t,x)\mathrm{diag}(1/t, 1, \dots, 1) \right|^{\frac{n}{n-1}}+\kappa^{\frac{n}{n-1}}\left|\nabla_{\mathbb{B}}u^{\epsilon}(t,x)\mathrm{diag}(1/t, 1, \dots, 1) \right|^{\frac{-(p-2)n} {n-1}}\right)^{1-n}\\&\cdot 1_{ \Gamma^{+}(u^{\epsilon},V)} \left(\frac{\frac{({t}^{p}f)_{\epsilon}^{-}}{|\nabla_\mathbb{B}u^{\epsilon}|^{p-2}}+(|n-p+1|+p-2)|t\partial_{t} u^{\epsilon}|}{n}\right)^n \frac{1}{t} \frac{dt}{t}dx\\ \leq& \frac{1}{n^n}\int_{G} 1_{ \Gamma^{+}(u^{\epsilon},V)} \left(\frac{\left(({t}^{p}f)_{\epsilon}^{-}\right)^n}{t^{(p-2)n}\kappa^n}+(|n-p+1|+p-2)^n{t}^n\right)\frac{1}{t} \frac{dt}{t}dx.
\end{aligned}
\end{equation}
We now estimate the left-hand side of the above inequality.
\begin{equation}\label{eq:41}\begin{aligned}
 &\int_{B(0,r)}\left(|\xi|^{\frac{n}{n-1}}+\kappa^{\frac{n}{n-1}}|\xi|^{\frac{-(p-2)n} {n-1}} \right)^{1-n} d \xi\geq 2^{2-n} \int_{B(0,r)} \frac{1}{|\xi|^n+\kappa^n|\xi|^{-(p-2) n}} \mathrm{~d}\xi\\=&
\frac{2^{2-n}}{n(p-1)} \omega_n \ln \left(\frac{r^{n(p-1)}}{\kappa^n}+1\right),\end{aligned}
\end{equation}
where  $ \omega_n$ denotes the surface area of the unit sphere in Classical Euclidean Space. For any $\sigma>0$, upon choosing $\displaystyle \kappa^n=\int_{G}  1_{ \Gamma^{+}(u^{\epsilon},V)} \left(({t}^{p}f)_{\epsilon}^{-}\right)^n\frac{1}{t^{(p-2)n+1} } \frac{dt}{t}dx+\sigma$, a direct calculation combining \eqref{1.12} and \eqref{eq:41} yields
\begin{equation}\label{eq:33}
\begin{aligned}
r\leq & \left(\exp\left(\frac{(p-1)2^{n-2}}{ \omega_nn^{n-1}}\left(1+\int_{G} 1_{ \Gamma^{+}(u^{\epsilon},V)} (|n-p+1|+p-2)^n{t}^{n-1} \frac{dt}{t}dx\right)\right)-1\right)^{\frac{1}{n(p-1)}}\\&\cdot\left( \int_{G} 1_{ \Gamma^{+}(u^{\epsilon},V)}  \left(({t}^{p}f)_{\epsilon}^{-}\right)^n\frac{1}{t^{(p-2)n+1} } \frac{dt}{t}dx+\sigma\right)^{\frac{1}{n(p-1)}}.
\end{aligned}
\end{equation}
Since  $f\in C(\mathbb{B})$, as $\epsilon\to 0$, by Fatou's Lemma and  Lemma \ref{lemma1.3},  we obtain
\begin{equation}\label{eq:10}
\begin{aligned}
r\leq & \left(\exp\left(\frac{(p-1)2^{n-2}}{ \omega_nn^{n-1}}\left(1+\int_{G} 1_{ \Gamma^{+}(u,V)} (|n-p+1|+p-2)^n{t}^{n-1} \frac{dt}{t}dx\right)\right)-1\right)^{\frac{1}{n(p-1)}}\\&\cdot \left(\int_{G}1_{ \Gamma^{+}(u,V)}{t}^{2n-1}\left(f^{-}\right)^n \frac{dt}{t}dx+\sigma\right)^{\frac{1}{n(p-1)}}.
\end{aligned}
\end{equation}
Since \eqref{eq:10} holds for any $0<r<r_0$ and $\sigma>0$, combining \eqref{eq:5}  and \eqref{eq:10}, \eqref{eq:13} implies $$
\begin{aligned}
&{\displaystyle\sup _{V} u-\displaystyle\sup _{\partial V} u^{+}}\\ \leq & \left(\exp\left(\frac{(p-1)2^{n-2}}{ \omega_nn^{n-1}}\left(1+\int_{\mathbb{B}} 1_{ \Gamma^{+}(u,V)} (|n-p+1|+p-2)^n{t}^{n-1} \frac{dt}{t}dx\right)\right)-1\right)^{\frac{1}{n(p-1)}}\\&\cdot {\operatorname{diam}(\mathbb{B})} \left(\int_{\mathbb{B}}1_{ \Gamma^{+}(u,V)}{t}^{2n-1}\left(f^{-}\right)^n \frac{dt}{t}dx\right)^{\frac{1}{n(p-1)}}.
\end{aligned}$$
Recalling the definition of $V$ in \eqref{eq:18}, since $u\in C(\overline{\mathbb{B}}\cup (\{0\}\times \overline{X}))$, as $\delta\to0,$  by Fatou's Lemma and Lemma \ref{lemma1.3},  we have
\begin{equation}
\begin{aligned}
&{\displaystyle\sup _{\mathbb{B}} u-\displaystyle\sup _{\partial \mathbb{B}\cup (\{0\}\times \overline{X})} u^{+}}\\ \leq & \left(\exp\left(\frac{(p-1)2^{n-2}}{ \omega_nn^{n-1}}\left(1+\int_{\Gamma^{+}(u,\mathbb{B})} (|n-p+1|+p-2)^n{t}^{n-1} \frac{dt}{t}dx\right)\right)-1\right)^{\frac{1}{n(p-1)}}\\&\cdot {\operatorname{diam}(\mathbb{B})}  \left(\int_{\Gamma^{+}(u,\mathbb{B})}{t}^{2n-1}\left(f^{-}\right)^n \frac{dt}{t}dx\right)^{\frac{1}{n(p-1)}}\leq C {\operatorname{diam}(\mathbb{B})} ||f^-||^{\frac{1}{p-1}}_{L_{n}^{\frac{1}{n}-1}(\Gamma^{+}(u,\mathbb{B}))},
\end{aligned}
\end{equation}

where $C$ is defined in \eqref{eq:43}.

\end{proof}

\textbf{Acknowledgements}   This work is supported by the  National Natural Science Foundation of China under the grants 12271269, and  the Fundamental Research Funds for the Central Universities.

\textbf{Author Contributions}
All authors contributed equally to the manuscript.

\textbf{Data availability}
No datasets were generated or analysed during the current study.

\section*{Declarations}

\textbf{Conflict of interest}
The authors declare no competing interests.

\end{document}